\documentclass[11pt]{article}
\usepackage[T1]{fontenc}
\usepackage{lmodern,microtype,amsmath,amssymb,amsthm,booktabs,longtable}
\usepackage[letterpaper,top=.90in,bottom=.90in,left=1.03in,right=1.03in]{geometry}
\usepackage{tikz}
\usepackage[hidelinks]{hyperref}
\usepackage{enumitem}
\hypersetup{pdftitle={Four-window Pearson determinants and the irrationality measure of zeta(3)},pdfauthor={Morley Davidson and Aravind Raja},pdfsubject={Diophantine approximation of Apery's constant}}
\newtheorem{theorem}{Theorem}[section]
\newtheorem{proposition}[theorem]{Proposition}
\newtheorem{lemma}[theorem]{Lemma}

\newcommand{\C}{\mathbb C}
\newcommand{\Z}{\mathbb Z}

\newcommand{\dd}{\,\mathrm d}

\newcommand{\TV}{\mathrm{TV}}
\newcommand{\J}{\mathcal J}
\newcommand{\one}{\mathbf1}
\newcommand{\capval}{4.612066287644}
\newcommand{\giturl}{https://github.com/morley988/improved-irrationality-measure-of-zeta3}
\newcommand{\repocite}{\href{\giturl}{the first author's \(\zeta(3)\) repository}}
\setlist{nosep}
\allowdisplaybreaks[1]
\title{\bfseries Four-window Pearson determinants\\
and the irrationality measure of \(\boldsymbol{\zeta(3)}\)}
\author{Morley Davidson \qquad Aravind Raja}
\date{December 2026}

\begin{document}
\maketitle
\begin{abstract}
We prove that the irrationality exponent of Ap\'ery's constant is less
than \(4.62\). We use a cubic Pearson determinant with four factorial
windows of independent lengths. Their product fixes the determinant,
but its factors can be distributed differently between the rows and
the columns at each prime. At the real place we deform an ellipse
enclosing the poles of the moment functional. A signed measure on this
contour bounds all coefficients of the perturbed determinant through
a single logarithmic-energy inequality.
\end{abstract}

\section{Introduction}\label{sec:intro}
Let \(\mu(\xi)\) denote the supremum of the real numbers \(u\) for which
\(\lvert\xi-p/q\rvert<q^{-u}\) holds for infinitely many reduced
fractions \(p/q\), \(q>0\). Ap\'ery's proof that
\(\zeta(3)=\sum_{n\ge1}n^{-3}\) is irrational also gave an upper bound
for this exponent.\footnote{The first author's debt to Ap\'ery's work
goes back to his graduate years at the University of Michigan, where
his first talk in the number theory seminar was on Ap\'ery's proof of
the irrationality of \(\zeta(3)\).} The rational approximations arise
from a recurrence in Ap\'ery's proof, from a triple integral in
Beukers's proof, and from remainder Pad\'e approximants in Pr\'evost's
approach \cite{apery,beukers,prevost}. Here we use the rational moment
functional underlying the last approach.

\begin{theorem}\label{th:main}
The irrationality exponent of \(\zeta(3)\) satisfies
\[
 \mu(\zeta(3))<\capval .
\]
\end{theorem}

We deduce the theorem from the inequality
\[
 \mu(\zeta(3))\le\frac{\gamma A}{D_J-\Lambda-E_\tau},
 \qquad D_J-\Lambda-E_\tau>0 .
\]
At stage \(N\) the determinant is a polynomial of degree at most
\(\gamma N\), and \(A\) determines the radius \(e^{-AN}\) of the disk
about \(\zeta(3)\) on which we estimate it. The real comparison
interval \(J\) gives a decay rate \(D_J\), and passing to a primitive
integer polynomial costs \(\Lambda\) in that rate. A signed measure
\(\tau\) on the contour can lower the required \(A\) at the expense
of its Green energy \(E_\tau\). Both quantities enter our choice of
the contour and its measure.

\begin{figure}[htbp]
\centering
\definecolor{polecolor}{RGB}{137,24,54}
\definecolor{supportcolor}{RGB}{30,70,132}
\definecolor{zerocolor}{RGB}{179,92,16}
\definecolor{shortcolor}{RGB}{26,104,61}
\begin{tikzpicture}[x=4.9cm,y=4.9cm,font=\footnotesize,
     axis/.style={->,gray!65,thin},poleband/.style={polecolor,line width=1.35pt},
     slit/.style={supportcolor,line width=1.35pt}]
 \node[anchor=west,font=\small\bfseries] at (-1.19,.315)
     {(a) The two-window ellipse};
 \draw[axis] (-1.17,0)--(1.06,0) node[black,right] {\(\operatorname{Re}z\)};
 \draw[axis] (0,-.20)--(0,.248) node[black,above] {\(\operatorname{Im}z\)};
 \filldraw[fill=polecolor!6,draw=polecolor,line width=.83pt]
     (-.57525,0) ellipse[x radius=.42525,y radius=.16];
 \draw[poleband] (-1,0)--(-.16,0);
 \draw[shortcolor,line width=1.4pt] (-.01,0)--(0,0);
 \draw[slit] (0,0)--(.92,0);
 \foreach \x/\y in {-.955/0,-.900/.068,-.800/.105,-.680/.122,
                         -.550/.125,-.420/.115,-.300/.088}{
    \fill[zerocolor] (\x,\y) circle[radius=1.35pt];
    \fill[zerocolor] (\x,-\y) circle[radius=1.35pt];}
 \foreach \x in {-1,-.16,.92}{\draw[thin] (\x,-.012)--(\x,.012);}
 \node[below left,inner sep=2pt] at (-1,-.02) {\(-1\)};
 \node[above right,inner sep=1.5pt] at (-.16,.018) {\(-s_2^2\)};
 \node[above,inner sep=2pt] at (.92,.012) {\(b_\mu^2\)};
 \node[polecolor,fill=white,inner sep=1pt] at (-.575,-.052) {poles};
 \node[polecolor] at (-.58,.210) {\(\gamma_{\rm out}\subset\{\operatorname{Re}z<0\}\)};
 \node[supportcolor] at (.52,-.073) {physical equilibrium interval};
 \node[zerocolor] at (-.62,-.220) {prescribed zeros \(\zeta_j,\overline{\zeta_j}\)};
\end{tikzpicture}
\par\smallskip
\begin{tikzpicture}[x=4.9cm,y=4.9cm,font=\footnotesize,
     axis/.style={->,gray!65,thin}]
 \node[anchor=west,font=\small\bfseries] at (-1.19,.408)
     {(b) The four-window contour};
 \draw[axis] (-1.17,0)--(1.06,0) node[black,right] {\(\operatorname{Re}z\)};
 \draw[axis] (0,-.265)--(0,.306) node[black,above] {\(\operatorname{Im}z\)};
 \filldraw[fill=polecolor!6,draw=polecolor,line width=.83pt]
     plot coordinates {
     (-1.0000004,-0.0000000) (-0.9999984,-0.0000031) (-0.9999923,-0.0000062) (-0.9999822,-0.0000093)
     (-0.9999680,-0.0000124) (-0.9999497,-0.0000156) (-0.9999274,-0.0000188) (-0.9999009,-0.0000220)
     (-0.9998703,-0.0000252) (-0.9998356,-0.0000285) (-0.9997967,-0.0000319) (-0.9997536,-0.0000353)
     (-0.9997063,-0.0000387) (-0.9996547,-0.0000422) (-0.9995988,-0.0000457) (-0.9995386,-0.0000493)
     (-0.9994740,-0.0000530) (-0.9994049,-0.0000567) (-0.9993313,-0.0000604) (-0.9992532,-0.0000642)
     (-0.9991704,-0.0000680) (-0.9990830,-0.0000718) (-0.9989908,-0.0000757) (-0.9988938,-0.0000795)
     (-0.9987919,-0.0000834) (-0.9986850,-0.0000873) (-0.9985731,-0.0000912) (-0.9984560,-0.0000951)
     (-0.9983336,-0.0000991) (-0.9982059,-0.0001030) (-0.9980728,-0.0001069) (-0.9979341,-0.0001108)
     (-0.9977897,-0.0001148) (-0.9976395,-0.0001188) (-0.9974833,-0.0001229) (-0.9973211,-0.0001272)
     (-0.9971527,-0.0001316) (-0.9969780,-0.0001362) (-0.9967967,-0.0001411) (-0.9966088,-0.0001464)
     (-0.9964140,-0.0001522) (-0.9962122,-0.0001585) (-0.9960032,-0.0001656) (-0.9957869,-0.0001736)
     (-0.9955630,-0.0001827) (-0.9953312,-0.0001930) (-0.9950915,-0.0002049) (-0.9948435,-0.0002185)
     (-0.9945870,-0.0002341) (-0.9943219,-0.0002521) (-0.9940477,-0.0002728) (-0.9937644,-0.0002965)
     (-0.9934715,-0.0003238) (-0.9931688,-0.0003550) (-0.9928561,-0.0003906) (-0.9925330,-0.0004311)
     (-0.9921992,-0.0004772) (-0.9918545,-0.0005294) (-0.9914984,-0.0005883) (-0.9911307,-0.0006546)
     (-0.9907511,-0.0007291) (-0.9903593,-0.0008124) (-0.9899548,-0.0009055) (-0.9895375,-0.0010090)
     (-0.9891070,-0.0011239) (-0.9886629,-0.0012511) (-0.9882051,-0.0013914) (-0.9877332,-0.0015460)
     (-0.9872470,-0.0017156) (-0.9867462,-0.0019013) (-0.9862306,-0.0021042) (-0.9857000,-0.0023253)
     (-0.9851542,-0.0025655) (-0.9845931,-0.0028261) (-0.9840164,-0.0031079) (-0.9834242,-0.0034120)
     (-0.9828163,-0.0037395) (-0.9821926,-0.0040914) (-0.9815531,-0.0044685) (-0.9808977,-0.0048720)
     (-0.9802263,-0.0053026) (-0.9795390,-0.0057613) (-0.9788356,-0.0062488) (-0.9781160,-0.0067660)
     (-0.9773801,-0.0073135) (-0.9766277,-0.0078921) (-0.9758585,-0.0085022) (-0.9750723,-0.0091446)
     (-0.9742685,-0.0098197) (-0.9734467,-0.0105280) (-0.9726061,-0.0112700) (-0.9717459,-0.0120461)
     (-0.9708651,-0.0128566) (-0.9699626,-0.0137021) (-0.9690370,-0.0145830) (-0.9680866,-0.0154997)
     (-0.9671096,-0.0164529) (-0.9661041,-0.0174430) (-0.9650675,-0.0184708) (-0.9639974,-0.0195371)
     (-0.9628908,-0.0206429) (-0.9617444,-0.0217893) (-0.9605549,-0.0229775) (-0.9593182,-0.0242092)
     (-0.9580302,-0.0254859) (-0.9566864,-0.0268097) (-0.9552816,-0.0281828) (-0.9538107,-0.0296078)
     (-0.9522677,-0.0310874) (-0.9506463,-0.0326250) (-0.9489399,-0.0342241) (-0.9471411,-0.0358887)
     (-0.9452420,-0.0376231) (-0.9432342,-0.0394322) (-0.9411085,-0.0413214) (-0.9388551,-0.0432964)
     (-0.9364631,-0.0453637) (-0.9339211,-0.0475304) (-0.9312164,-0.0498039) (-0.9283354,-0.0521927)
     (-0.9252634,-0.0547059) (-0.9219840,-0.0573532) (-0.9184797,-0.0601453) (-0.9147313,-0.0630939)
     (-0.9107176,-0.0662113) (-0.9064155,-0.0695112) (-0.9017996,-0.0730079) (-0.8968419,-0.0767172)
     (-0.8915116,-0.0806556) (-0.8857747,-0.0848410) (-0.8795935,-0.0892920) (-0.8729262,-0.0940284)
     (-0.8657264,-0.0990707) (-0.8579426,-0.1044398) (-0.8495173,-0.1101567) (-0.8403862,-0.1162419)
     (-0.8304777,-0.1227148) (-0.8197115,-0.1295920) (-0.8079975,-0.1368860) (-0.7952351,-0.1446032)
     (-0.7813113,-0.1527406) (-0.7661001,-0.1612821) (-0.7494612,-0.1701928) (-0.7312392,-0.1794127)
     (-0.7112643,-0.1888473) (-0.6893538,-0.1983559) (-0.6653161,-0.2077378) (-0.6389595,-0.2167140)
     (-0.6101060,-0.2249070) (-0.5786152,-0.2318182) (-0.5444207,-0.2368061) (-0.5075828,-0.2390711)
     (-0.4683611,-0.2376561) (-0.4273055,-0.2314757) (-0.3853556,-0.2193949) (-0.3439259,-0.2003725)
     (-0.3049352,-0.1736761) (-0.2707264,-0.1391491) (-0.2438305,-0.0974615) (-0.2265760,-0.0502443)
     (-0.2206231,0.0000000) (-0.2265760,0.0502443) (-0.2438305,0.0974615) (-0.2707264,0.1391491)
     (-0.3049352,0.1736761) (-0.3439259,0.2003725) (-0.3853556,0.2193949) (-0.4273055,0.2314757)
     (-0.4683611,0.2376561) (-0.5075828,0.2390711) (-0.5444207,0.2368061) (-0.5786152,0.2318182)
     (-0.6101060,0.2249070) (-0.6389595,0.2167140) (-0.6653161,0.2077378) (-0.6893538,0.1983559)
     (-0.7112643,0.1888473) (-0.7312392,0.1794127) (-0.7494612,0.1701928) (-0.7661001,0.1612821)
     (-0.7813113,0.1527406) (-0.7952351,0.1446032) (-0.8079975,0.1368860) (-0.8197115,0.1295920)
     (-0.8304777,0.1227148) (-0.8403862,0.1162419) (-0.8495173,0.1101567) (-0.8579426,0.1044398)
     (-0.8657264,0.0990707) (-0.8729262,0.0940284) (-0.8795935,0.0892920) (-0.8857747,0.0848410)
     (-0.8915116,0.0806556) (-0.8968419,0.0767172) (-0.9017996,0.0730079) (-0.9064155,0.0695112)
     (-0.9107176,0.0662113) (-0.9147313,0.0630939) (-0.9184797,0.0601453) (-0.9219840,0.0573532)
     (-0.9252634,0.0547059) (-0.9283354,0.0521927) (-0.9312164,0.0498039) (-0.9339211,0.0475304)
     (-0.9364631,0.0453637) (-0.9388551,0.0432964) (-0.9411085,0.0413214) (-0.9432342,0.0394322)
     (-0.9452420,0.0376231) (-0.9471411,0.0358887) (-0.9489399,0.0342241) (-0.9506463,0.0326250)
     (-0.9522677,0.0310874) (-0.9538107,0.0296078) (-0.9552816,0.0281828) (-0.9566864,0.0268097)
     (-0.9580302,0.0254859) (-0.9593182,0.0242092) (-0.9605549,0.0229775) (-0.9617444,0.0217893)
     (-0.9628908,0.0206429) (-0.9639974,0.0195371) (-0.9650675,0.0184708) (-0.9661041,0.0174430)
     (-0.9671096,0.0164529) (-0.9680866,0.0154997) (-0.9690370,0.0145830) (-0.9699626,0.0137021)
     (-0.9708651,0.0128566) (-0.9717459,0.0120461) (-0.9726061,0.0112700) (-0.9734467,0.0105280)
     (-0.9742685,0.0098197) (-0.9750723,0.0091446) (-0.9758585,0.0085022) (-0.9766277,0.0078921)
     (-0.9773801,0.0073135) (-0.9781160,0.0067660) (-0.9788356,0.0062488) (-0.9795390,0.0057613)
     (-0.9802263,0.0053026) (-0.9808977,0.0048720) (-0.9815531,0.0044685) (-0.9821926,0.0040914)
     (-0.9828163,0.0037395) (-0.9834242,0.0034120) (-0.9840164,0.0031079) (-0.9845931,0.0028261)
     (-0.9851542,0.0025655) (-0.9857000,0.0023253) (-0.9862306,0.0021042) (-0.9867462,0.0019013)
     (-0.9872470,0.0017156) (-0.9877332,0.0015460) (-0.9882051,0.0013914) (-0.9886629,0.0012511)
     (-0.9891070,0.0011239) (-0.9895375,0.0010090) (-0.9899548,0.0009055) (-0.9903593,0.0008124)
     (-0.9907511,0.0007291) (-0.9911307,0.0006546) (-0.9914984,0.0005883) (-0.9918545,0.0005294)
     (-0.9921992,0.0004772) (-0.9925330,0.0004311) (-0.9928561,0.0003906) (-0.9931688,0.0003550)
     (-0.9934715,0.0003238) (-0.9937644,0.0002965) (-0.9940477,0.0002728) (-0.9943219,0.0002521)
     (-0.9945870,0.0002341) (-0.9948435,0.0002185) (-0.9950915,0.0002049) (-0.9953312,0.0001930)
     (-0.9955630,0.0001827) (-0.9957869,0.0001736) (-0.9960032,0.0001656) (-0.9962122,0.0001585)
     (-0.9964140,0.0001522) (-0.9966088,0.0001464) (-0.9967967,0.0001411) (-0.9969780,0.0001362)
     (-0.9971527,0.0001316) (-0.9973211,0.0001272) (-0.9974833,0.0001229) (-0.9976395,0.0001188)
     (-0.9977897,0.0001148) (-0.9979341,0.0001108) (-0.9980728,0.0001069) (-0.9982059,0.0001030)
     (-0.9983336,0.0000991) (-0.9984560,0.0000951) (-0.9985731,0.0000912) (-0.9986850,0.0000873)
     (-0.9987919,0.0000834) (-0.9988938,0.0000795) (-0.9989908,0.0000757) (-0.9990830,0.0000718)
     (-0.9991704,0.0000680) (-0.9992532,0.0000642) (-0.9993313,0.0000604) (-0.9994049,0.0000567)
     (-0.9994740,0.0000530) (-0.9995386,0.0000493) (-0.9995988,0.0000457) (-0.9996547,0.0000422)
     (-0.9997063,0.0000387) (-0.9997536,0.0000353) (-0.9997967,0.0000319) (-0.9998356,0.0000285)
     (-0.9998703,0.0000252) (-0.9999009,0.0000220) (-0.9999274,0.0000188) (-0.9999497,0.0000156)
     (-0.9999680,0.0000124) (-0.9999822,0.0000093) (-0.9999923,0.0000062) (-0.9999984,0.0000031)
     (-1.0000004,0.0000000)
     } -- cycle;
 \draw[polecolor,line width=1.35pt] (-1,0)--(-.2335607666,0);
 \draw[shortcolor,line width=1.4pt] (-.0153721252,0)--(0,0);
 \draw[supportcolor,line width=1.35pt] (0,0)--(.7856695044,0);
 \foreach \x in {-1,-.2335607666,.7856695044}{
    \draw[thin] (\x,-.015)--(\x,.015);}
 \node[below left,inner sep=2pt] at (-1,-.018) {\(-1\)};
 \node[above left,inner sep=1.5pt] at (-.235,.017) {\(-s_4^2\)};
 \node[above,inner sep=2pt] at (.7856695044,.015) {\(\beta^2\)};
 \node[polecolor,fill=white,inner sep=1pt] at (-.62,-.070) {poles};
 \node[polecolor,inner sep=1pt] at (-.48,.294) {\(\Gamma\)};
 \node[supportcolor] at (.415,-.085) {comparison interval \(J\)};
\end{tikzpicture}
\caption{The contours in the \(z\)-plane, with the same scale on all
axes. Panel (a) follows Figure~1 of \cite{raja}. The prescribed zeros
and the physical endpoint are shown schematically. In panel (b) the
charge is distributed along \(\Gamma\), which crosses the real axis
\(3.99205\times10^{-7}\) to the left of \(-1\) at its left intercept.
The short green segments at the origin indicate the numerator zero
intervals.}\label{fig:contours}
\end{figure}
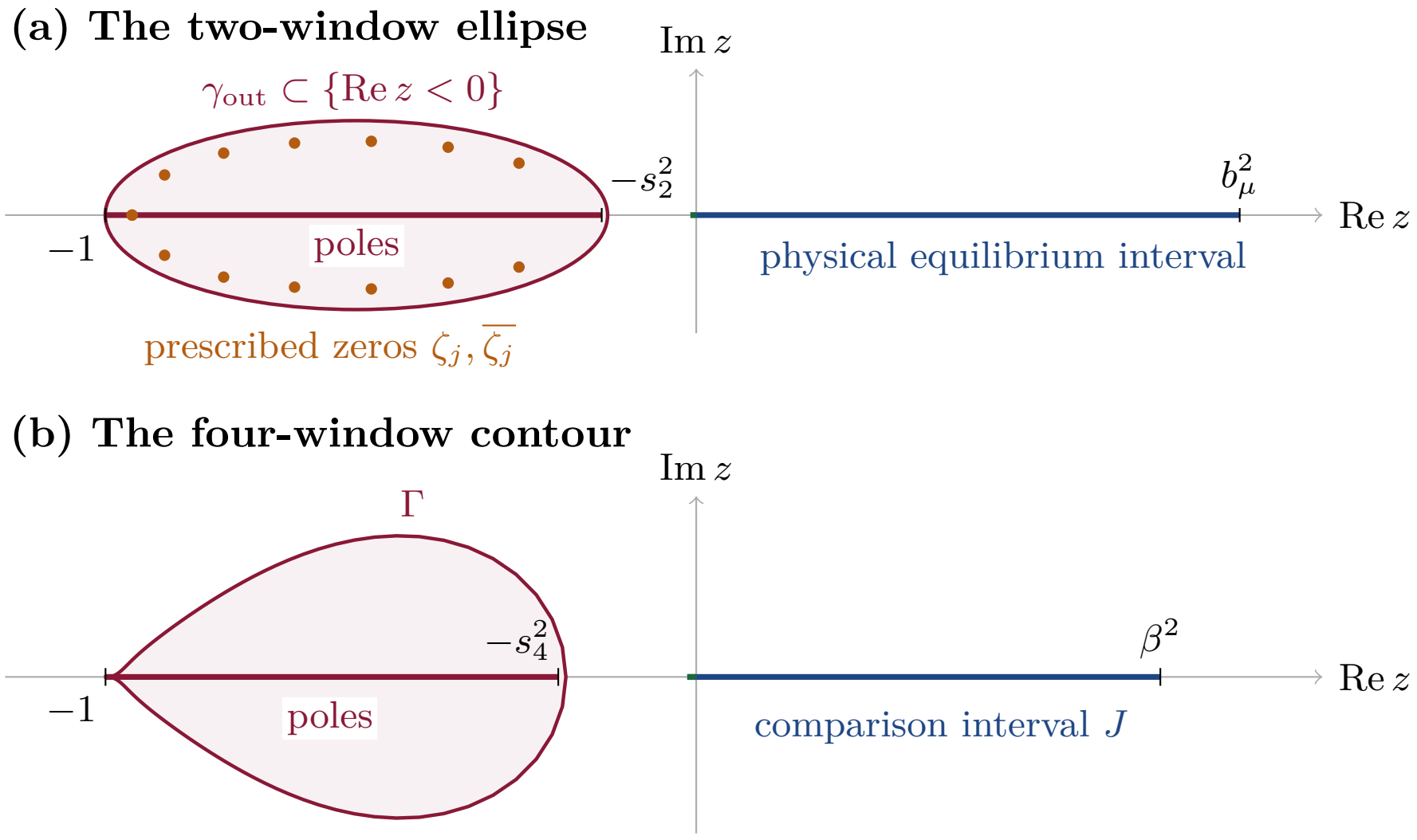

The first author used two unequal factorial windows to produce an
integer polynomial of controlled degree from a cubic Pearson
determinant \cite{davidson}. The second author placed its pole interval
inside an ellipse in the left half-plane and used prescribed zeros of
test polynomials to estimate the determinant near \(\zeta(3)\)
\cite{raja}. The pole interval is separated from the positive real
axis, where the same functional at \(\zeta(3)\) has a positive measure.
Figure~\ref{fig:contours} shows the position of each contour relative
to the poles and the real interval.

In the quintic case, independently chosen windows helped the first
author bring the bound for \(\mu(\zeta(5))\) below \(43.62\)
\cite{davidson5}. That work combined Fauzan's factorial determinants
with Litsey's reflection argument \cite{fauzan,litsey}.
At a prime \(p\), the reflection interchanges two residue classes.
The division of the four windows between the row and column factors
can be chosen to exploit a rank deficiency in that pairing. At the
real place, retaining the interactions among the contour points
gives one estimate for all the exterior powers
(Section~\ref{sec:energy}). Table~\ref{tab:history} places the
result among earlier bounds for \(\mu(\zeta(3))\).

\begin{table}[htbp]\centering\small
\caption{Selected upper bounds for \(\mu(\zeta(3))\). An ellipsis
indicates the leading digits of the cited exponent.}\label{tab:history}
\begin{tabular}{@{}llr@{}}\toprule
Year & Source & Bound\\ \midrule
1979 & Ap\'ery \cite{apery} & \(13.41782\ldots\)\\
1987 & Dvornicich and Viola \cite{dv} & \(12.74359\ldots\)\\
1990 & Hata \cite{hata90} & \(8.8302837\ldots\)\\
2000 & Hata \cite{hata00} & \(7.377956\ldots\)\\
2001 & Rhin and Viola \cite{rv} & \(5.513891\)\\
2026 & Niedbala Giraudin \cite{giraudin} & \(5.5138800\)\\
2026 & Romero \cite{romero} & \(5.513747\)\\
2026 & Leibtag et al. \cite{leibtag} & \(5.4197\)\\
2026 & Davidson \cite{davidson} & \(4.9738393197\ldots\)\\
2026 & Raja \cite{raja} & \(4.813771119817\)\\
2026 & Davidson and Raja (Theorem~\ref{th:main}) & \(\capval\)\\ \bottomrule
\end{tabular}
\end{table}

The second author verified his two-window bound
\(\mu(\zeta(3))\le 4.813771119817\) in Lean \cite{raja}.
For a slightly weaker version of our joint bound, he used Lean~4.36.0
to check the algebraic and combinatorial lemmas, the geometric
conditions, and the exact rational transfer inequality. External
programs certified the numerical inputs. Lean verification of
Theorem~\ref{th:main} is underway and will be
made available in \repocite{} \cite{davidson}. The numerical
supplement reproduces the finite inequalities used here
(Section~\ref{sec:cert}).

\subsection*{Acknowledgements}
The first author is grateful to Hugh Montgomery, whose course in
transcendence theory at Michigan sparked his lasting interest in the
arithmetic of zeta values.

\subsection*{Acknowledgement of AI assistance}
In our respective parts of this research, we used the latest models
then available through OpenAI's ChatGPT, Google's Gemini, and
Anthropic's Claude to explore determinant families, develop arguments, run computational
experiments, prepare numerical certificates, assist with Lean
formalization, and research the literature. We also used ChatGPT and
Codex in preparing the manuscript. We take full responsibility for
the mathematical correctness, computations, originality, references,
and final contents of the manuscript.

\section{The cubic determinant}\label{sec:pencil}
Put \(\xi=\zeta(3)\), \(H_n^{(3)}=\sum_{j=1}^n j^{-3}\), and
\(H_0^{(3)}=0\). With \(B_n\) denoting the Bernoulli numbers,
\(B_1=-1/2\), the cubic functional is determined by
\begin{align}
 \J_X(t^k)&=\frac{(-1)^k(2k+3)}2 B_{2k+2}\quad(k\ge0),\nonumber\\
 \J_X\bigl((t+i^2)^{-1}\bigr)
    &=i^2(X-H_{i-1}^{(3)})-\frac1{2i}-\frac12
       \quad(i\ge1).\label{eq:functional}
\end{align}
Polynomial division and partial fractions suffice for every entry.
We use the cubic moment and Stieltjes identities of
\cite[\S\S3 and 7.1]{davidson}.
They identify \(\J_\xi\) with integration in \(t=x^2\) against
\[
 4\pi^2x^3\sum_{a\ge1}a^2e^{-2\pi ax}\dd x,\qquad x>0.
\]
Write \(D_n(t)=\prod_{j=1}^n(t+j^2)\) and \(D_0=1\).
For the rest of the paper fix
\begin{equation}
 (s_1,s_2,s_3,s_4,\delta)=
 \tfrac1{12800}(322,1242,1587,6186,12132),\qquad
 \gamma=1-s_4=\tfrac{3307}{6400}.\label{eq:parameters}
\end{equation}
Take \(N\) through positive multiples of \(12800\) and set
\(m_i=s_iN\), \(h=\delta N\). Define
\begin{align}
 R_N(t)&=\frac{\prod_{i=1}^4 D_{m_i}(t)}{D_N(t)},&
 H_N(X)&=\big[\J_X(t^{a+b}R_N(t))\big]_{0\le a,b<h},\nonumber\\
 S_N&=\frac{(N!)^{2h}4^{h-1}}{
       \prod_{i=1}^4(m_i!)^{2h}\prod_{j=1}^{h-1}((2j)!)^2},&
 F_N(X)&=S_N\det H_N(X).\label{eq:pencil}
\end{align}
In \(R_N\) the longest window cancels the poles with \(j\le m_4\).
The slope \(M_N=\partial_X H_N\) is a sum of rank-one evaluation
forms at the remaining \(N-m_4\) nodes. Hence
\(\deg F_N\le\gamma N\). The matrix \(H_N(\xi)\) is positive definite,
so \(F_N(\xi)>0\).

\begin{lemma}\label{lem:simple}
All finite zeros of \(F_N\) are simple.
\end{lemma}
\begin{proof}
Put \(z=t/N^2\), choose \(d\) strictly between \(s_4^2\) and
\((s_4+1/N)^2\), and change to the basis in powers of \(u=-z-d\).
Write \(G=H_N(\xi)\) and \(M=M_N\) in this basis. At a pole
\(-i^2\), the slope in \eqref{eq:functional} is \(i^2\).
The slope moment of \(u^j\) is therefore, up to a common scalar,
the coefficient of \(u^{-1}\) at infinity in \(u^jzR_N(N^2z)\).
It equals a fixed nonzero multiple of \(h_{j+2+\sum_i m_i-N}\), where
\[
 \sum_{j\ge0}h_jv^j=
 \frac{\prod_{B}(1+Bv)}
      {\prod_{k>m_4}^{N}(1-A_kv)},\qquad A_k=(k/N)^2-d>0 ,
\]
and \(h_j=0\) for \(j<0\). The numerator contains \(B=d\) and one
\(B=d-(k/N)^2>0\) for each uncancelled numerator zero, counted
with multiplicity. The coefficient sequence of \(1+Bv\) has a
totally nonnegative upper bidiagonal Toeplitz matrix. That of
\((1-Av)^{-1}\) has, up to positive diagonal scalings, the upper
triangular matrix of ones. Cauchy--Binet gives total nonnegativity
for their product. Reversing the rows of any minor of the Hankel
matrix \(M\) turns it into a Toeplitz minor. Thus its weak sign
depends only on the order of the minor.

Put \(D=\operatorname{diag}((-1)^a)_{0\le a<h}\). Every minor of
\(DGD\) is strictly positive, by the integral determinant identity
applied to the two generalized Vandermonde determinants in \(z+d>0\).
Jacobi's complementary-minor identity implies that every minor of
\(G^{-1}\) is strictly positive. Consequently, up to a common sign,
each nonzero column of the \(k\)th compound of \(G^{-1}M\) is strictly
positive. For \(k\le\operatorname{rank}M\), permuting these columns
and the corresponding rows to the front leaves a strictly positive
principal block and a zero diagonal block. Perron--Frobenius gives a
simple eigenvalue of strictly greatest modulus. The compound eigenvalues
are the products of \(k\) eigenvalues of \(G^{-1}M\). Taking successive
\(k\) shows that its nonzero eigenvalues have distinct moduli. They
are real since \(G^{-1}M\) is similar to \(G^{-1/2}MG^{-1/2}\).
The finite roots are \(\xi-1/\lambda\) for these nonzero eigenvalues.
\end{proof}

\begin{lemma}[Transfer]\label{lem:transfer}
Suppose \(P_N=a_NF_N\in\Z[X]\) for positive rational \(a_N\).
If, for some \(g,A>0\),
\[
 \sup_{|v|\le e^{-AN}}|P_N(\xi+v)|\le e^{-(g+o(1))N^2},
\]
then \(\mu(\xi)\le\gamma A/g\).
\end{lemma}
\begin{proof}
Given \(u>\gamma A/g\), choose \(\gamma/g<t<u/A\), and take the first
stage \(N\ge t\log q\). The stage spacing is bounded, so
\(N=t\log q+O(1)\). If \(|p/q-\xi|<q^{-u}\), then \(p/q\) is in the
concentric disk of half the radius for large \(q\). By
Lemma~\ref{lem:simple}, one of \(P_N(p/q),P'_N(p/q)\) is nonzero.
Multiplying by \(q^{\deg P_N}\) in the first case and by
\(q^{\deg P_N-1}\) in the second gives a nonzero integer.
The corresponding absolute value is at least \(q^{-\gamma N}\).
Cauchy's inequality bounds either value by
\(2e^{AN}e^{-(g+o(1))N^2}\). This contradicts \(g>\gamma/t\) as
\(q\to\infty\).
\end{proof}

\section{From the ellipse to the four-window contour}\label{sec:contour}
The variable \(z=t/N^2\) places all the slope poles in
\([-1,-s_4^2]\). If \(f\) occurs in an entry of \(H_N\), the
coefficient of \(X\) in \(\J_X(f)\) is the sum of the residues of
\(-tf(t)\) at its finite poles. It can therefore be written as an
integral over any positively oriented simple contour around these
poles. For two windows the second author used the ellipse
\cite[Eq.~(5.2)]{raja}
\begin{equation}
 z=-\frac{2301}{4000}+\frac{1701}{4000}\cos\theta
                     +i\frac4{25}\sin\theta,\qquad
 (s_1,s_2)=(1/10,2/5).                             \label{eq:oldellipse}
\end{equation}
Its real intercepts are \(-2001/2000\) and \(-3/20\). The latter
lies strictly between the rightmost possible pole, \(-4/25\), and
the numerator zero interval \([-1/100,0]\). The entire ellipse
lies to the left of the physical integration axis.

For \eqref{eq:parameters} we use
\begin{align}
 w(\theta)&=\cos\theta+i\sum_{j=1}^8 h_j\sin(j\theta),\nonumber\\
 z(\theta)&=-\frac{\ell+r}{2}
       +\frac{\ell-r}{2}\frac{w(\theta)+\kappa}{1+\kappa w(\theta)},
      \qquad -\pi\le\theta\le\pi .                         \label{eq:curve}
\end{align}
Here \(\ell=1.000000399205\), \(r=0.220623100804\),
and \(\kappa=-0.947512249747\). The eight integers \(10^{12}h_j\), in order, are
\[
\begin{array}{rrrr}
141746558437,& 96318628983,&-2167046049,&-31245391971,\\
-8215959535,&2742477471,&392596565,&-275472778 .
\end{array}
\]
With \(U_j(\cos\theta)=\sin((j+1)\theta)/\sin\theta\), the polynomial
\(\sum_{j=1}^8 h_jU_{j-1}(x)\) lies strictly between zero and one for
\(-1\le x\le1\). This follows by rational subdivision in the Bernstein
basis, as checked in the supplement. Thus \(w\) is a simple closed
curve in the closed unit disk with real intercepts \(\pm1\). The real
M\"obius map in \eqref{eq:curve} preserves the disk and fixes \(\pm1\).
The resulting contour \(\Gamma\) crosses the real axis at
\(-\ell<-1\) and \(-r>-s_4^2\). It encloses every active pole, and
\(\operatorname{Re}z\le-r<0\) throughout.

\section{A bound on the whole determinant}\label{sec:energy}
Consider the coefficient of \(v^2\) in \(F_N(\xi+v)\).
In Andr\'eief's integral for this coefficient, two variables
\(z_1,z_2\) lie on the contour and the remaining \(h-2\) variables
\(x_k\) lie on the positive real axis. Taking absolute values in
the squared Vandermonde gives the factors
\[
 |z_1-z_2|^2
 \prod_{k=1}^{h-2}|(x_k-z_1)(x_k-z_2)|^2
 \prod_{k<l}|x_k-x_l|^2 .
\]
The middle product is the contribution of two prescribed zeros
in the real variables, as in \cite[\S5.2, Eq.~(5.5)]{raja}.
The factor \(|z_1-z_2|^2\) also records the interaction between
the two contour points. For the coefficient of \(v^j\), every pair
of the \(j\) contour points contributes such a factor. Taking
logarithms therefore gives a single pair energy on the union of
the contour and the real axis for every \(j\).

Define
\[
 I_s(z)=\int_0^s\log|z+u^2|\dd u,\qquad
 L(z)=\sum_{i=1}^4 I_{s_i}(z)-I_1(z),\qquad
 V(x)=2\pi\sqrt{x}-L(x)\quad(x\ge0).
\]
The contour weight of the slope has logarithm \(NL(z)+o(N)\) after
the common powers of \(N\) have been removed. On the positive axis
the corresponding external field is \(V\). Indeed the factorial products
give Riemann sums for the \(I_s\), and the first exponential
in the physical density gives \(2\pi\sqrt{x}\).
Stirling's formula applied to \eqref{eq:pencil}, including the
Vandermonde scaling under \(t=N^2z\), leaves the constant
\begin{equation}
 C=-2\delta+2\delta\sum_i s_i(1-\log s_i)
            +3\delta^2-2\delta^2\log(2\delta)                  \label{eq:C}
\end{equation}
per \(N^2\).

For a signed measure \(\alpha\), write
\(U_\alpha(z)=\int\log|z-w|\dd\alpha(w)\) and
\(I(\alpha)=\int U_\alpha\dd\alpha\). Fix \(J=[0,b]\).
Section~\ref{sec:real} constructs a real signed measure \(\eta\) of
mass \(\delta\) on \(J\) for which \(2U_\eta-V=c_J\) there. Set
\[
 P_J[V]=2U_\eta-c_J,\quad H_J=I(\eta)-\int V\dd\eta,\quad D_J=-C-H_J.
\]
Let \(G_J(z,w)\) be the positive Green function of
\(\overline{\C}\setminus J\), and \(g_\infty(z)=G_J(z,\infty)\).
For a finite-energy real signed measure \(\tau\) on \(\Gamma\),
invariant under complex conjugation, let \(\widehat\tau\) be its sweep
onto \(J\) by harmonic measure. Put
\[
 \nu=\eta+\tau-\widehat\tau,\quad
 K=\int g_\infty\dd\tau,\quad c=c_J+2K,\quad
 E_\tau=\iint G_J(z,w)\dd\tau(z)\dd\tau(w).
\]
We write \(G_J\tau(z)=\int G_J(z,w)\dd\tau(w)\).

\begin{proposition}\label{prop:mixed}
Suppose \(2U_\nu(x)-V(x)\le c\) for \(x\ge0\), and
\begin{equation}
 A\ \ge\ \max_{z\in\Gamma}\bigl(P_J[V](z)+L(z)-2G_J\tau(z)\bigr).
                                                               \label{eq:A}
\end{equation}
Then
\[
 \limsup_{N\to\infty}\frac1{N^2}
  \log\sup_{|v|\le e^{-AN}}|F_N(\xi+v)|\le -D_J+E_\tau .
\]
\end{proposition}
\begin{proof}
Define \(Q=V\) on the positive axis and \(Q=A-L\) on \(\Gamma\).
The sweep identity is \(U_{\tau-\widehat\tau}=K-G_J\tau\).
The two hypotheses give \(2U_\nu-Q\le c\) on the union of the two
sets. For any positive finite-energy measure \(\sigma\) of mass
\(\delta\) on this union, the logarithmic energy of the zero-mass
measure \(\sigma-\nu\) is nonpositive \cite[Ch.~I]{safftotik}. Hence
\begin{equation}
  I(\sigma)-\int Q\dd\sigma
  \le \int (2U_\nu-Q)\dd\sigma-I(\nu)
  \le\delta c-I(\nu)=H_J+E_\tau.                             \label{eq:dual}
\end{equation}
For the last equality, the mutual energy of \(\eta\) and
\(\tau-\widehat\tau\) is \(\delta K\), since \(G_J\tau=0\) on \(J\).
Also \(I(\tau-\widehat\tau)=-E_\tau\), and
\(\delta c_J=2I(\eta)-\int V\dd\eta\).

Apply Andr\'eief's formula to the physical measure plus \(v\)
times the contour measure representing the slope. For the coefficient
of \(v^j\) let the empirical measure give mass \(1/N\) to each of the
\(j\) contour nodes and \(h-j\) real nodes. Its mass is \(\delta\).
Writing the nodes as \(t_a\), the sum
\(N^{-2}\sum_{a\ne b}\log|t_a-t_b|\) gives the normalized logarithm
of the squared modulus of the Vandermonde. For \(|v|\le e^{-AN}\)
each contour node contributes external
field \(A-L(z)\), and each real node contributes \(V(x)\).

For clarity, the limiting upper estimate can first be taken on a
compact real interval. Truncate the pair kernel from below at \(-M\).
Its diagonal changes the normalized sum by \(O(M/N)\).
Weak compactness of the empirical measures gives the upper bound for
the truncated functional. Letting \(M\) increase gives the supremum
of the untruncated functional, by compactness and monotone convergence
of the upper bounds. For the unbounded interval one can use the compactifying
kernel \(\log|z-w|-\tfrac12\log(1+|z|^2)-\tfrac12\log(1+|w|^2)\).
The adjusted real field \(V(x)-\delta\log(1+x^2)\) tends to \(+\infty\)
like \(2\pi\sqrt{x}\). This provides exponential confinement in the
moment integral. A fixed integrable factor can be reserved before taking
its supremum. The density at zero and its exponential tail are estimated
in \cite[\S7.1]{davidson}. On the real axis
\(\sum_{k=1}^{sN}\log(x+(k/N)^2)=NI_s(x)+O(\log N)\) uniformly for
\(x\ge0\), by the monotone Riemann sums of \cite[\S7.3]{davidson}.
On the contour, cancel the longest prefix in \(R_N\) first. Its
remaining zeros lie in \([-s_3^2,0]\) and its poles in \([-1,-s_4^2]\).
Both intervals are a positive distance from \(\Gamma\).
The uniform contour Riemann-sum estimate of
\cite[proof of Theorem~5.1]{raja} then applies to each remaining
factorial product. These errors are \(o(N^2)\) after summation over
the \(h\) nodes. The binomial
factors, the arclengths, and the determinant normalizations of order
\(h!\) likewise have logarithm \(o(N^2)\). Applying
\eqref{eq:dual} and adding \eqref{eq:C} proves the proposition.
\end{proof}

\section{The real comparison interval}\label{sec:real}
We take \(b=\beta^2\) with \(\beta=44319/50000=0.88638\).
The interval \(J\) supports an auxiliary signed measure, so its
endpoint can be chosen along with the contour charge. Put
\[
 c_0(u)=2+\one_{(0,1)}(u)-\sum_i\one_{(0,s_i)}(u),\quad
 d_u=u\sqrt{b+u^2},\quad d(z)=\sqrt{-z}\sqrt{b-z}.
\]
The square roots are positive on the negative real axis.
For \(x>0\), \(V'(x)=\int_0^\infty c_0(u)/(x+u^2)\dd u\).
Let \(\omega\) be the arcsine probability measure on \(J\).
The measure with boundary value \(2U_\eta=V+c_J\) is given by
\begin{equation}
 \frac{\dd\eta}{\dd\omega}(x)
 =\delta+\frac12\int_0^\infty c_0(u)
                \left(\frac{d_u}{x+u^2}-1\right)\dd u .
                                                           \label{eq:eta}
\end{equation}
Indeed \(d_u/(x+u^2)\) is the density relative to \(\omega\) of the
harmonic measure of \(J\) seen from \(-u^2\). Each parenthesis has
mean zero. Sweeping the logarithmic source at \(-u^2\) gives its
boundary value on \(J\) up to a constant, which proves the assertion.
The possible logarithmic singularity of the density at \(x=0\) is
integrable against \(\omega\).

Write \(x=b(1+\cos\theta)/2\) and
\[
 r_u=\frac{\sqrt{b+u^2}-u}{\sqrt{b+u^2}+u},\qquad
 v_j=\int_0^\infty c_0(u)r_u^j\dd u,\qquad V_0=\int V\dd\omega .
\]
The \(j\)th cosine coefficient of \(V\) is \(2(-1)^{j+1}v_j/j\).
The cosine moments of \(\eta\) are \((-1)^jv_j/2\) for \(j\ge1\).
Substituting in the cosine expansion of \(\log|x-y|\) gives
\begin{equation}
 H_J=\delta^2\log(b/4)-\delta V_0+
               \frac12\sum_{j\ge1}\frac{v_j^2}{j}.           \label{eq:H}
\end{equation}
All integrations in this formula reduce to real endpoint values. For
example, if \(y_s=\beta/(s+\sqrt{s^2+\beta^2})\), the substitution
\(u=\beta\sinh t\) gives
\[
 \int_0^s r_u^j\dd u
  =\frac{\beta}{2}\left(\frac{1-y_s^{2j-1}}{2j-1}
                         +\frac{1-y_s^{2j+1}}{2j+1}\right).
\]
At \(s=\infty\) use \(y_s=0\). In particular
\(|v_j|\le\|c_0\|_\infty\beta\,2j/(4j^2-1)\). After \(12\,288\)
terms the omitted part of \eqref{eq:H} is less than
\(2.927\cdot10^{-9}\).

It remains to check the real-axis hypothesis of
Proposition~\ref{prop:mixed}. Equality holds on \(J\). For \(x>b\),
the Cauchy transform of \eqref{eq:eta} and the sweep identity give
\begin{align}
 (2U_\nu-V)'(x)&=\frac{R(x)}{\sqrt{x(x-b)}},\nonumber\\
 R(x)&=2\delta+\int_0^\infty c_0(u)
            \left(\frac{d_u}{x+u^2}-1\right)\dd u
       -2\operatorname{Re}\int_\Gamma\frac{d(z)}{x-z}\dd\tau(z).
                                                          \label{eq:R}
\end{align}
Put \(u_*=s_2\) and \(S_b=\int_0^\infty
c_0(u)u/(b+u^2)^{3/2}\dd u\).
The function \(c_0\) is nonpositive below \(u_*\) and nonnegative above.
The multiplier \((b+u^2)/(x+u^2)\) is increasing in \(u^2\).
Also \(|d(z)/(b-z)|\le1\) and \(|x-z|\ge x+u_*^2\) on \(\Gamma\).
Subtracting \(R(b)\) in \eqref{eq:R} yields
\begin{equation}
 R(x)\le R(b)-\frac{x-b}{x+u_*^2}
          \bigl((b+u_*^2)S_b-2\|\tau\|_{\TV}\bigr).         \label{eq:guard}
\end{equation}
Define \(J_0(\beta)=\int_0^\infty c_0(u)(1-u/\sqrt{u^2+\beta^2})\dd u\).
Then \(S_b=J'_0(\beta)/\beta\), and
\[
 -R(b)=J_0(\beta)-2\delta+
             2\operatorname{Re}\int_\Gamma\sqrt{\frac{-z}{b-z}}\dd\tau(z).
\]
For the charge specified below, the last expression exceeds
\(0.00017174\). The parenthesis in \eqref{eq:guard} exceeds \(1.6216\).
Consequently \(2U_\nu-V\) decreases to the right of \(J\), which gives
the required inequality on the whole positive axis.

\section{The contour charge and its energy}\label{sec:charge}
We use the image under \eqref{eq:curve} of the real, even density
\begin{equation}
 \dd\tau(z(\theta))=
 \left(c_0^*+2\sum_{j=1}^{126}c_j^*\cos(j\theta)\right)
              \frac{\dd\theta}{2\pi}.                         \label{eq:charge}
\end{equation}
The rational coefficients are given in Appendix~\ref{app:charge}.
The mass is \(c_0^*=0.112036280613\). Parseval gives
\(\|\tau\|_{\TV}\le((c_0^*)^2+2\sum_{j\ge1}(c_j^*)^2)^{1/2}
 <0.175269953\), the bound used in \eqref{eq:guard}.
In the disk coordinate
\[
 q(z)=-\frac{b}{(\sqrt{-z}+\sqrt{b-z})^2},\qquad
 G_J(z,w)=\log\left|\frac{1-q(z)\overline{q(w)}}{q(z)-q(w)}\right|,
\]
one has \(\sup_\Gamma |q|<0.362181\).
The harmonic continuation of the real field has a convenient expression
in this coordinate. With \(v_j,V_0\) from Section~\ref{sec:real},
\[
 P_J[V](z)=V_0-2\delta\log|q(z)|
       +2\operatorname{Re}\sum_{j\ge1}
                 \frac{(-1)^{j+1}v_j}{j}\,q(z)^j .
\]
Its boundary values on \(J\) are \(V\), by the cosine expansion,
and its logarithmic growth at infinity is \(2\delta\log|z|+O(1)\).
These properties determine the continuation. The field calculation
retains \(65\) terms and uses the bound for \(|v_j|\) following
\eqref{eq:H} on the geometric tail.

The singular part of the Green kernel can be integrated exactly.
Write \(a=(\ell-r)/2\), \(v=(\theta+\phi)/2\),
\(u=(\theta-\phi)/2\). From the sine difference identity one finds
\begin{align}
 -\log|w(\theta)-w(\phi)|
   &=-\log|e^{i\theta}-e^{i\phi}|+K_0(\theta,\phi),\nonumber\\
 K_0(\theta,\phi)
   &=-\frac12\log\left(\sin^2v+
          \left[\sum_{j=1}^8h_j\cos(jv)U_{j-1}(\cos u)\right]^2
                                     \right).                 \label{eq:K0}
\end{align}
The energy contribution of the first term equals
\(\sum_{j=1}^{126}(c_j^*)^2/j\). Passing from \(w\) to \(z\)
adds \(\log|1+\kappa w(\theta)|+\log|1+\kappa w(\phi)|
-\log(a(1-\kappa^2))\). For the remaining Green terms the identity
\[
 z-z'=-\frac b4\,\frac{(q-q')(1-qq')}{qq'}
\]
follows from the inverse map \(z=b(2+q+q^{-1})/4\).
Conjugate symmetry makes the moments \(\int q^j\dd\tau\) real.
The integrals of the smooth disk logarithms thus reduce to convergent
moment series. For example, the integral of
\(\log|1-q\overline{q'}|\) against \(\dd\tau\,\dd\tau'\)
is \(-\sum_{j\ge1}|\int q^j\dd\tau|^2/j\).

To bound \eqref{eq:K0}, the checker encloses both complex factors
\(\sin v\pm i\sum_jh_j\cos(jv)U_{j-1}(\cos u)\). Varying one angle
at a time in a strip of half-width \(1/80\) leaves a lower bound
of \(0.00583\) for their moduli. The periodic trapezoidal rule with
\(5120\) nodes then bounds the Fourier aliases by geometric tails.
The calculation projects the regular potential through mode \(2370\),
retains the first \(440\) modes for point evaluation, and bounds the
discarded part in absolute value. The bound for the separately
computed disk moments uses \(8192\) periodic midpoint nodes.
Finally, on a normalized angular subinterval of width \(h_0\), the
larger endpoint enclosure for the field in \eqref{eq:A} is increased
by \(h_0^2\sup|f''|/8\). Subdivision stops when this upper value is
below the proposed cap. The upper half of the contour requires
\(74\,724\) subintervals. The resulting bounds are
\begin{equation}
 \max_\Gamma(P_J[V]+L-2G_J\tau)\le6.63767067980409387,\qquad
 E_\tau\le0.05974652002294048.                             \label{eq:AE}
\end{equation}

\section{Divisibility at a prime}\label{sec:prime}
For a rational polynomial let \(v_p^G\) be the least \(p\)-adic
valuation of its coefficients. Taking the reciprocal of the rational
content of \(F_N\) gives a positive rational \(a_N\) for which
\(P_N=a_NF_N\) is primitive integral. Hence
\[
 \log a_N=-\sum_{p\ {\rm prime}} v_p^G(F_N)\log p .
\]
A common factor of \(p\) in the coefficients contributes a saving,
and a denominator divisible by \(p\) contributes a cost. We may take
the strongest available lower bound for \(v_p^G(F_N)\) separately at
each prime. We bound \(\limsup N^{-2}\log a_N\) by \(\Lambda\).
The scalar \(S_N\) of
\eqref{eq:pencil} occurs both in this calculation and in \eqref{eq:C}.

Set \(x=N/p\). For \(1\le c\le(p-1)/2\), let \(n_c\) be the number of
indices \(1\le j\le N\) congruent to \(c\) or \(-c\bmod p\).
Let \(n_{i,c}\) be the analogous count up to \(m_i\). A partition
\(I_L\sqcup I_R=\{1,2,3,4\}\) writes the numerator as a row factor
times a column factor. Put \(b_{s,c}=\sum_{i\in I_s}n_{i,c}\).
The matrix in the monomial basis depends only on their product, so
valuation bounds from distinct partitions apply to the same
determinant. Transposition identifies the complementary choices.

\subsection{Local bases and reflected classes}
Fix a compact prime band \(0<b_0\le p/N\le b_1\le1\).
Reserve a fixed number \(L_0\) of basis elements at zero, chosen
larger than \(10(1+\delta+\sum_i s_i)/b_0+10\).
On side \(s\) choose multiplicities
\[
 k_{s,c}=T_s-b_{s,c}+e_{s,c},\qquad e_{s,c}\in\{0,1\},\qquad
 L_0+\sum_{c>0} k_{s,c}=h .
\]
Here \(T_s\) is the integer part of
\((h-L_0+\sum_{c>0}b_{s,c})/((p-1)/2)\). Distribute the extra
indices in decreasing order of \((n_c,b_{s,c})\),
breaking ties in increasing order of \(c\). Use the partition wherever
these multiplicities are nonnegative. With \(u_0=t\) and
\(u_c=t+c^2-cp\), the polynomials
\(u_c^i\prod_{d\ne c}u_d^{k_{s,d}}\), \(0\le i<k_{s,c}\),
including \(k_{s,0}=L_0\), form a unimodular basis at \(p\).
Reduction modulo \(p\) gives the primary summands at distinct nodes
\(-c^2\).

The cubic local functional and its reflection identity are given in
\cite[Eqs.~(16)--(17)]{davidson}. Litsey uses reflection in the
quintic setting \cite[\S6]{litsey}. The two-window cubic rank bound
is \cite[Theorem~3.1]{raja}. We describe the local
calculation for four prefixes. The weight of an ordinary row or column is
\[
 w_{s,c,i}=i+b_{s,c}-(n_c+2)/2.
\]
The valuation of a paired entry is at least the sum of its weights.
Indeed in the substitution \(t=-(d+pY)^2\), each numerator factor
congruent to \(-d^2\) contributes one local order. At a foreign
nonzero class the excess over the required order is at least
\(1+e_{s,d}-e_{s,c}+(n_c-n_d)/2\ge0\). The pole counts differ by
at most one and the larger counts have priority for extra indices.
At a surviving pole \(-j^2\) of class \(d\),
\(v_p(D'_N(-j^2))=n_d-1\). The loss from the cubic harmonic number
in \eqref{eq:functional} is at most three on this band. On the
polynomial quotient the same estimate follows from Bernoulli
distribution, applied on each residue class to the derivative of
\((d+pY)^3Q(-(d+pY)^2)\), as in
\cite[Lemma~4.1 and the proof of Theorem~4.3]{davidson}.
More explicitly, if the partial fraction decomposition of the product
of two basis vectors and the four prefixes divided by \(D_N\) has
polynomial part \(Q\), then
\[
 \J_X(Q)=\frac1{2p^2}\sum_{d=0}^{p-1}
  {\cal B}_Y\frac{\mathrm d}{\mathrm dY}
       \bigl((d+pY)^3Q(-(d+pY)^2)\bigr),\qquad {\cal B}_Y(Y^j)=B_j .
\]
This follows first on monomials from the distribution identity for
Bernoulli polynomials. For total weight \(W\) the simple residues
have valuation at least \(W+3\). Subtracting their contributions
before division by \(D_N\) gives Gauss order at least \(W+2\)
for \(Q(-(d+pY)^2)\). On a fixed band \(W\) is bounded. The
coefficients of degree \(j\) before differentiation have valuation
at least \(j\) by integrality, so degrees \(j\ge p\) cannot affect
the leading symbol, even after a Bernoulli denominator.
The zero-class reserve absorbs the doubled local orders at zero.
Its total cost per prime is bounded on each fixed band. Summing the
ordinary weights gives the contribution
\begin{equation}
 \frac12\sum_{s,c}k_{s,c}(k_{s,c}+2b_{s,c}-n_c-3).          \label{eq:weights}
\end{equation}

Let \(E\) be the sites with even \(n_c\) and \(G\subset E\) the sites
with every \(n_{i,c}\) even. The signed roots of each prefix in a class
occur in the successive order \(0,-1,1,-2,2,\ldots\) in the local
variable \(Y\). Even prefix counts give a reflection-invariant local
factor. To see the parity of the leading cubic functional, write
\(K=\{a:1\le|c+pa|\le N\}\), \(L_K(Y)=\prod_{a\in K}(Y-a)\),
and let \(I_P\) be the remainder of a local numerator \(P\) modulo
\(L_K\). Its simple residues and its polynomial part give, up to a
common unit,
\[
 \sum_{a\in K}\frac{H_{\max(a,-1-a)}^{(3)} P(a)}{L_K'(a)}
      +\frac12{\cal B}_Y\!\left(\left(\frac{P-I_P}{L_K}\right)'\right).
\]
Indeed \(p^3H_{|c+pa|-1}^{(3)}
\equiv H_{\max(a,-1-a)}^{(3)}\pmod p\). For even \(\#K\) the
reflection fixes \(K,L_K\) and this harmonic weight, and reverses
the sign of \(L_K'\). The derivative of the reflected polynomial
quotient also changes sign, since
\({\cal B}_Y(f(-1-Y))={\cal B}_Y(f(Y))\).
At a site of \(G\) the local prefixes are fixed as well.
Thus monomials of the same parity in
\(Y+1/2\) pair to zero. At other sites of \(E\) we use the dimension
bound on the same local pairing. An extra site's top coordinate can
also reach the next degree at a nonextra site. The rank estimate in
Appendix~\ref{app:rank} accounts for these coordinates before taking
the determinant. If \(h_s^E=\sum_{c\in E}k_{s,c}\) and \(r_0\) bounds
the rank of the integral-weight block, the gain over
\eqref{eq:weights} is at least \((h_L^E+h_R^E)/2-r_0\), up to
the bounded reserve cost. Each null vector gains half a weight by
integrality against the complementary half-integral block. The
two sides can be lifted separately.

\subsection{The complementary polynomial rank}
There is another useful estimate when \(1<x<3\). At a site with
counts \(n=n_c\), \(b_c=\sum_i n_{i,c}\), choose \(k\) residue nodes.
Their number is bounded by \(n-\max_i n_{i,c}\). The two
Vandermonde determinants in their minor give valuation at least
\(k(k-1)\). At most \(n-2\) indices incur the cubic harmonic loss.
The resulting pole cost is bounded above by
\[
                 3\min(k,n-2)+k(n-b_c-k).
\]
At an empty numerator site with \(n=2\), the two opposite residues
have cancelling leading coefficients and their combined evaluation
is integral by the low-node pairing in
\cite[proof of Proposition~5.1]{davidson}. They may be absorbed into the
integral part there.

For the complementary polynomial part, let \(m=(p-1)/2\),
\(\epsilon=(-1)^m\). For the integral quotient at infinity one uses
\[
 p\J_X([R]_+)\equiv
 -\tfrac12[t^{-1}]_\infty\,\frac{R(t)}{(t^m-\epsilon)^2}\pmod p.
\]
On a monomial of degree \(jm-1\), both sides give
\(-(j-1)\epsilon^j/2\), by von Staudt--Clausen. The other degrees
give zero. The selected nodes supply \(k\) zeros in each complementary
factor. The square in the denominator adds two orders, so the
remaining pole order is at most \((n+2-b_c-2k)_+\).
The residue pairing factors through the local polynomial quotient of
this dimension, giving the same upper bound for its rank.
There is a further bound on the polynomial part. The first
nonintegral cubic Bernoulli moment occurs at degree \(p-2\),
since the coefficient of \(B_{p-1}\) in the earlier moment is
divisible by \(p\). Thus, in units of \(p\), the rank of the
possible nonintegral polynomial block is bounded asymptotically by
\[
       T(x)=\bigl((\textstyle\sum_i s_i+2\delta-1)x-1\bigr)_+ .
\]
For the monomial estimate, we use the mixed-minor argument of
\cite[Proposition~5.1]{davidson} and \cite[Theorem~2.1]{raja}.
Give these
polynomial dimensions weight one. At each residue site give its
\(j\)th available node the positive part of the incremental cost
\(3\one_{j\le n-2}+n-b_c-2j+1\). Integral pairs at empty
two-node sites have already been absorbed. Sum the largest \(h\)
weights, allowing the unused dimensions weight zero.
The calculation compares this bound with the complementary rank
estimate and the admissible partition estimates. For \(p>N\),
the simple residues are integral singly or in reflected pairs.
The cost before scalar normalization, divided by \(p\), is then
at most \(\min(T(x),\delta x)+o(1)\).

\subsection{Integration of the prime costs}
With \(y=c/p\in(0,1/2)\), the count for length \(vN\) is, away from
endpoints,
\[
 \ell_v(x,y)=1+\lfloor vx-y\rfloor+\lfloor vx+y\rfloor .
\]
Its integral in \(y\) is \(vx\).
For a fixed compact \(x\)-range the counting errors at the finitely
many floor and allocation boundaries are \(O(1)\) per prime off
small neighborhoods of the walls. The weighted prime number theorem,
followed by shrinking those neighborhoods, integrates each cost
against \(x^{-3}\dd x\). The scalar in \eqref{eq:pencil} has
limiting valuation divided by \(p\) equal to
\[
 2\delta x\left(\lfloor x\rfloor-\sum_i\lfloor s_i x\rfloor\right)
 -2J_1(\delta x),\qquad
 J_1(t)=t\lfloor2t\rfloor-\tfrac14\lfloor2t\rfloor(\lfloor2t\rfloor+1).
\]
For the very small primes, apply the interpolation argument of
\cite[proof of Lemma~5.2]{davidson}. For the present windows its integer-valued
input is \(D_m(-a^2)/(m!)^2=(-1)^m\binom{a-1}{m}\binom{a+m}{m}\).
The product of four such polynomials still has degree \(O(N)\) and
is integer-valued. The resulting local loss is \(O(h\log_p(C_1N))\).
Summing below \(N/M\) and dividing by \(N^2\) gives \(O(1/M)+o(1)\).
This justifies passage from fixed bands to the infinite integral.

On each finite chamber the admissible costs are affine in \(x\).
For a line \(u+vx\) on \([l,r]\) the weighted integral is exactly
\(u(l^{-2}-r^{-2})/2+v(l^{-1}-r^{-1})\). We take the least available
upper bound on each chamber, dividing also at intersections of lines.
The outer contribution through \(x=3\) and the upper sum from \(3\)
to \(X_0=3600\), respectively, are
\[
      \frac{21367344797}{19660800000},\qquad
      -\frac{176175027911985576}{10^{18}} .
\]
The negative second term records the net divisibility gained on
\(3\le x\le X_0\).

For \(x>X_0\) the cost has common leading term \(xF(x)\), with
\[
             F(x)=2\delta\left(1+\{x\}-\sum_i\{s_i x\}\right).
\]
The contribution of the leading term satisfies
\[
 \int_{X_0}^\infty F(x)x^{-2}\dd x\le-0.00026359348405612358.
\]
For example, with \(t>0\), repeated integration by parts gives
\[
 \int_X^\infty\frac{\{t x\}-1/2}{x^2}\dd x
  =-\sum_{j=2}^8\frac{B_j(\{tX\})}{j\,t^{j-1}X^j}+\varepsilon,
 \qquad |\varepsilon|\le\frac{1}{240\,t^7X^8}.
\]
The error bound follows from \(\sup_{0\le u\le1}|B_8(u)|=1/30\).
Applying this formula at \(t=1,s_1,s_2,s_3,s_4\) gives the stated
rational upper estimate. For the bounded remainder we may drop
the nonnegative reflection gain. Put \(f_v(x)=B_2(\{vx\})\),
\(B_2(t)=t^2-t+1/6\), and \(H_s=\delta+\sum_{i\in I_s}s_i\).
For a partition the resulting upper integrand is
\begin{align}
 8Q_I(x)={}&\tfrac53-4f_{2\delta}-2f_2
    +\sum_i(-2f_{2s_i}-2f_{1-s_i}+2f_{1+s_i})\nonumber\\
 &+4\sum_{\substack{i<j\\i,j\ {\rm on\ the\ same\ side}}}
      (f_{s_i-s_j}-f_{s_i+s_j})
    +\sum_{s=L,R}(f_{2H_s}+f_{2(H_s-1)}).                \label{eq:cov}
\end{align}
To see the covariance terms, put \(B_s=b_s-2(H_s-\delta)x\),
\(D=\ell_1-2x\), and \(\eta_s=e_s-\{2H_sx\}\). The centered length
is \(k_s-2\delta x=\eta_s-B_s\). Its quadratic contribution in
\eqref{eq:weights}, with the sign of a denominator cost, becomes
\(B_s^2-\eta_s^2+\eta_sD-B_sD\). On the half interval with uniform
probability the covariance of two folded counts of lengths \(a,b\)
equals \(f_{a-b}-f_{a+b}\), by integrating their two floor
functions. The covariance of nested indicators of means \(u,v\)
is \(\min(u,v)-uv\). Substitution and the scalar fractional term
\(\tfrac12\{2\delta x\}(1-\{2\delta x\})\) give \eqref{eq:cov}.

Each \(Q_I\) has period \(12800\). Its unweighted integral on a bin
of width \(1/256\) is rational, by the primitive \(B_3(\{vx\})/(3v)\)
for \(v\ne0\). The checker takes the smallest such upper integral
on each bin and sums over \(512\) periods. The coefficient sums in
\eqref{eq:cov} give \(|Q_I|\le16\). Variation of \(x^{-3}\) costs
at most \(16/(256X_0^3)\). The unvisited tail costs at most
\(8/(X_0+512\cdot12800)^2\). With outward rounding the whole
remainder contributes at most \(5791446511000/10^{21}\).
Combining the four terms gives
\begin{equation}
      \limsup_{N\to\infty}\frac{\log a_N}{N^2}
                      \le\Lambda\le0.91036074133917109.       \label{eq:La}
\end{equation}

\section{The numerical bounds and their verification}\label{sec:cert}
The four estimates in Table~\ref{tab:rates} come from distinct parts
of the determinant. The decay \(D_J\) comes from the real interval,
the cost \(\Lambda\) from clearing the rational content, and the
pair \(A,E\) from the field and Green energy of the contour charge.
We use the displayed decimals as exact rationals.

\begin{table}[htbp]\centering
\caption{Directed bounds for the four-window determinant. Here
\(g=D_J-\Lambda-E_\tau\).}\label{tab:rates}
\begin{tabular}{@{}lll@{}}\toprule
Quantity & Direction & Certified endpoint\\ \midrule
Degree rate \(\gamma\)       & exact       & \(3307/6400\)\\
Real-interval decay \(D_J\)  & lower bound & \(1.71376719221974150\)\\
Denominator cost \(\Lambda\) & upper bound & \(0.91036074133917109\)\\
Contour field in \eqref{eq:A} & upper bound \(A\)& \(6.63767067980409387\)\\
Green energy \(E_\tau\)      & upper bound \(E\)& \(0.05974652002294048\)\\
Decay after all costs \(g\)  & lower bound & \(0.74365993085762993\)\\
\bottomrule\end{tabular}
\end{table}

\begin{proof}[Proof of Theorem~\ref{th:main}]
Equation~\eqref{eq:H} and the real-axis estimate \eqref{eq:guard}
give the real part of Proposition~\ref{prop:mixed}.
Equation~\eqref{eq:AE} supplies its contour hypothesis.
Multiplying by the scalar \(a_N\) from Section~\ref{sec:prime}
costs at most \(\exp((\Lambda+o(1))N^2)\) by \eqref{eq:La}.
Subtracting the two upper costs in Table~\ref{tab:rates} from the
lower real decay gives its last entry, which is positive.
Lemma~\ref{lem:transfer} and exact rational division now give
\[
 \mu(\zeta(3))\le
 \frac{3307}{6400}\,
 \frac{6.63767067980409387}{0.74365993085762993}
 =\frac{2195077693811213842809}{475942355748883155200}
 <4.612066287644 . \qedhere
\]
\end{proof}

\subsection{Reproducing the computation}
The numerical supplement contains the rational window and contour data,
the four programs that produce the directed bounds, and their outputs.
The prime calculation integrates the piecewise affine bounds with
integer arithmetic. A second calculation integrates the periodic
remainder in \eqref{eq:cov}. The real-energy calculation uses directed
decimal intervals. The contour calculation uses binary intervals,
with MPFR enclosures for the elementary functions.
The final comparison uses the hexadecimal endpoints of the binary
intervals, so it can be repeated with rational arithmetic alone.
The command \texttt{python3 verify.py} checks the supplied outputs,
the geometry conditions, and the rational inequality above. The
supplement gives the commands for regenerating all four outputs.

As a separate check on the four-window construction, the second
author tested determinants at \(N=32\) and \(N=64\) using exact
rational \(p\)-adic Gauss valuations and Cholesky positivity tests.
He also checked the cubic Bernoulli congruence in \(680\) cases
using exact arithmetic.

\appendix
\section{A rank count for the reflected classes}\label{app:rank}
Use the sets \(G\subset E\) and multiplicities \(k_{s,c}\) of
Section~\ref{sec:prime}. For \(i=0,1\), put
\(p_i(k)=\lfloor(k+1-i)/2\rfloor\), the number of integers
\(0\le j<k\) of parity \(i\). Fix a side \(s\), write \(t\) for
the other side, and restrict trials to the monomials of parity \(i\)
on \(G\). Subtracting the number of opposite-parity tests on \(G\)
leaves
\[
 u_i=\sum_{c\in G}\bigl(p_i(k_{s,c})-p_{1-i}(k_{t,c})\bigr).
\]
Only an extra site's top coordinate can enter a nonextra site
above its nominal range of degrees. To count the conditions this
imposes, form the following four numbers.
\begin{align*}
 T_s&=\#\{c\in G:e_{s,c}=1,\ k_{s,c}>0,\ k_{s,c}-1\equiv i\pmod2\},\\
 B_s&=\#\{c\in E:e_{s,c}=0,\ (c\notin G\ \text{or}\ k_{s,c}\not\equiv i\pmod2)\},\\
 T_t&=\#\{c\in E:e_{t,c}=1,\ k_{t,c}>0,\
                 (c\notin G\ \text{or}\ k_{t,c}-1\equiv i\pmod2)\},\\
 B_t&=\#\{c\in G:e_{t,c}=0,\ k_{t,c}\not\equiv i\pmod2\}.
\end{align*}
At most \(\min(T_s,B_s)\) constraints keep the trials zero off \(G\)
and of pure parity on \(G\). Once the opposite-parity tests have
been included in \(u_i\), the remaining extra tops on the test
side impose at most \(\min(T_t,B_t)\) further constraints.
The trials for the two parities have disjoint coordinate supports.
Writing \(y_+=\max(y,0)\), we obtain the following lower bound on
the nullity on side \(s\), namely
\[
 \nu_s^{(1)}=\sum_{i=0}^1
        \bigl(u_i-\min(T_s,B_s)-\min(T_t,B_t)\bigr)_+ .
\]
For a second bound, delete all extra top trial coordinates.
At \(c\in E\) put \(a_c=(k_{s,c}-e_{s,c})_+\) and
\(b_c=k_{t,c}+1-e_{t,c}\). The remaining trials are supported at
their own sites. Each site gains at least \((a_c-b_c)_+\).
At \(c\in G\), pairing opposite parities improves this to
\(\sum_{i=0}^1(p_i(a_c)-p_{1-i}(b_c))_+\).
Let \(\nu_s^{(2)}\) be the sum of these bounds over \(E\) and set
\(\nu_s=\max(\nu_s^{(1)},\nu_s^{(2)})\). Applying the argument
on both sides gives
\[
         r_0=\min(h_L^E-\nu_L,h_R^E-\nu_R).
\]
Completing the two nullspaces to bases over the residue field gives
the gain \((h_L^E+h_R^E)/2-r_0\) used after \eqref{eq:weights}.

\section{The cosine coefficients of the contour measure}\label{app:charge}
The entries below are the integers \(a_j=10^{12}c_j^*\) in
\eqref{eq:charge}. Together with \eqref{eq:parameters},
\eqref{eq:curve} and \(\beta=44319/50000\), they specify the
measure and its support.

\begingroup\small
\setlength{\tabcolsep}{5pt}\renewcommand{\arraystretch}{.94}
\begin{longtable}{@{}rr@{\hspace{1.1em}}rr@{\hspace{1.1em}}rr@{\hspace{1.1em}}rr@{}}
\toprule
\(j\) & \(a_j\) & \(j\) & \(a_j\) & \(j\) & \(a_j\) & \(j\) & \(a_j\)\\ \midrule
\endfirsthead
\multicolumn{8}{c}{Cosine coefficients (continued)}\\[2pt]
\toprule
\(j\) & \(a_j\) & \(j\) & \(a_j\) & \(j\) & \(a_j\) & \(j\) & \(a_j\)\\ \midrule
\endhead
\midrule\endfoot
\bottomrule\endlastfoot
\(0\) & \(112036280613\) & \(32\) & \(-3788145336\) & \(64\) & \(-920443367\) & \(96\) & \(-157086305\)\\
\(1\) & \(49590475249\) & \(33\) & \(-3434355945\) & \(65\) & \(-418751856\) & \(97\) & \(132977541\)\\
\(2\) & \(-10548166472\) & \(34\) & \(-2526437784\) & \(66\) & \(129331012\) & \(98\) & \(392111080\)\\
\(3\) & \(-39398289890\) & \(35\) & \(-1252333039\) & \(67\) & \(632311323\) & \(99\) & \(583622553\)\\
\(4\) & \(-42314870674\) & \(36\) & \(127719843\) & \(68\) & \(1006610437\) & \(100\) & \(681117344\)\\
\(5\) & \(-33433298657\) & \(37\) & \(1383045782\) & \(69\) & \(1197579622\) & \(101\) & \(675048517\)\\
\(6\) & \(-21655226757\) & \(38\) & \(2299139606\) & \(70\) & \(1179986154\) & \(102\) & \(570872063\)\\
\(7\) & \(-7064879054\) & \(39\) & \(2757460530\) & \(71\) & \(967955783\) & \(103\) & \(388715450\)\\
\(8\) & \(6068985611\) & \(40\) & \(2705034065\) & \(72\) & \(603307319\) & \(104\) & \(157934178\)\\
\(9\) & \(14395857790\) & \(41\) & \(2197808918\) & \(73\) & \(154476567\) & \(105\) & \(-85569202\)\\
\(10\) & \(17278121213\) & \(42\) & \(1345732920\) & \(74\) & \(-302323860\) & \(106\) & \(-307423259\)\\
\(11\) & \(16218983525\) & \(43\) & \(325674885\) & \(75\) & \(-689963912\) & \(107\) & \(-478646963\)\\
\(12\) & \(12249597291\) & \(44\) & \(-685753005\) & \(76\) & \(-948906311\) & \(108\) & \(-578073905\)\\
\(13\) & \(6736007928\) & \(45\) & \(-1510554675\) & \(77\) & \(-1041170499\) & \(109\) & \(-597894665\)\\
\(14\) & \(898641784\) & \(46\) & \(-2028259686\) & \(78\) & \(-959475555\) & \(110\) & \(-540493487\)\\
\(15\) & \(-4013377636\) & \(47\) & \(-2164766221\) & \(79\) & \(-723334733\) & \(111\) & \(-418822920\)\\
\(16\) & \(-7397830979\) & \(48\) & \(-1927212006\) & \(80\) & \(-378652077\) & \(112\) & \(-253390677\)\\
\(17\) & \(-8867519475\) & \(49\) & \(-1373160330\) & \(81\) & \(15108504\) & \(113\) & \(-67664514\)\\
\(18\) & \(-8538665733\) & \(50\) & \(-620832364\) & \(82\) & \(391170509\) & \(114\) & \(113691902\)\\
\(19\) & \(-6695177219\) & \(51\) & \(195889170\) & \(83\) & \(690097840\) & \(115\) & \(270813852\)\\
\(20\) & \(-3939122338\) & \(52\) & \(930746962\) & \(84\) & \(865915172\) & \(116\) & \(388795589\)\\
\(21\) & \(-829399219\) & \(53\) & \(1468936339\) & \(85\) & \(896192319\) & \(117\) & \(459311775\)\\
\(22\) & \(2011614756\) & \(54\) & \(1726450729\) & \(86\) & \(781201981\) & \(118\) & \(482121200\)\\
\(23\) & \(4167365177\) & \(55\) & \(1679674974\) & \(87\) & \(545864185\) & \(119\) & \(462551443\)\\
\(24\) & \(5320770109\) & \(56\) & \(1349271724\) & \(88\) & \(231708707\) & \(120\) & \(410450040\)\\
\(25\) & \(5427147710\) & \(57\) & \(809771141\) & \(89\) & \(-107704285\) & \(121\) & \(337443528\)\\
\(26\) & \(4561339590\) & \(58\) & \(159268038\) & \(90\) & \(-418065223\) & \(122\) & \(257912630\)\\
\(27\) & \(3005265450\) & \(59\) & \(-483835154\) & \(91\) & \(-651118234\) & \(123\) & \(180602011\)\\
\(28\) & \(1075061662\) & \(60\) & \(-1014919047\) & \(92\) & \(-774348694\) & \(124\) & \(113838402\)\\
\(29\) & \(-839559335\) & \(61\) & \(-1347791695\) & \(93\) & \(-772041419\) & \(125\) & \(60686644\)\\
\(30\) & \(-2434683924\) & \(62\) & \(-1439270210\) & \(94\) & \(-650719417\) & \(126\) & \(32780991\)\\
\(31\) & \(-3451191161\) & \(63\) & \(-1283340438\) & \(95\) & \(-432973174\) &  & \\
\end{longtable}
\endgroup

\end{document}